\documentclass[11pt]{article}

\usepackage[T1]{fontenc}
\usepackage{lmodern}
\usepackage[margin=1in]{geometry}
\usepackage{amsmath,amssymb,amsthm}
\usepackage[hidelinks]{hyperref}

\newtheorem{theorem}{Theorem}
\newtheorem{lemma}[theorem]{Lemma}
\DeclareMathOperator{\qn}{qn}
\DeclareMathOperator{\width}{width}

\title{A Quadratic Lower Bound on the Queue Number\\
       of Two-Dimensional Posets}
\author{Chengrui Zhang}
\date{12.7.2026}

\begin{document}
\maketitle

\begin{abstract}
Let \(F(w)\) be the maximum queue number of a finite poset of order
dimension at most two and width at most \(w\). We construct posets
showing that \(\liminf_{w\to\infty}F(w)/w^2\ge 1/4\).
Together with Pupyrev's upper bound \(F(w)\le w(w+1)/2\), this gives
\(F(w)=\Theta(w^2)\) and answers his question about a subquadratic bound.
\end{abstract}

\section{Introduction}

A queue layout of a poset \(P\) consists of a linear extension \(L\)
and a partition of its cover edges into queues. Edges \(uv\) and \(xy\)
are nested if \(u<_L x<_L y<_L v\), and a queue contains no such pair.
The queue number \(\qn(P)\) is the minimum number of queues over all
such layouts \cite{HP97}. A set of pairwise nested edges is a
\emph{rainbow}. Write \(h(P,L)\) for the largest rainbow size in \(L\).
Then \(\qn(P)=\min_L h(P,L)\). Indeed, strict nesting partially orders
the edges, and assigning each edge the length of a longest nesting
chain ending at it partitions the edges into \(h(P,L)\) queues.

Let \(F(w)=\max\{\qn(P):\dim(P)\le 2,\ \width(P)\le w\}\).
Pupyrev \cite[Theorems 1 and 2]{Pup23} proved that
\(2(w-1)\le F(w)\le w(w+1)/2\) for \(w\ge 2\) and asked whether
\(F(w)=o(w^2)\). Felsner, Ueckerdt, and Wille \cite{FUW21} proved a
quadratic lower bound for general posets and developed a
two-dimensional auxiliary construction that we use below.
The matchings used to enclose smaller posets follow Pupyrev's
recursive construction \cite[Section 3]{Pup23}. We place incoming
and outgoing matchings in a common pair of coordinate orders.

\begin{theorem}\label{thm:main}
For each real \(\alpha\) with \(0<\alpha<1/2\), there is an integer
\(M\) such that
\[
  F(w)\ge \frac{\alpha}{2}(w-M)^2
  \qquad\text{for every integer } w>M.
\]
Consequently, \(\liminf_{w\to\infty}F(w)/w^2\ge 1/4\).
\end{theorem}

\section{A two-dimensional construction}

We represent a poset of dimension at most two by two total orders
\(X\) and \(Y\), called its coordinate orders. An element precedes
another in the poset exactly when it precedes it in both orders.
For a linear extension \(L\), let \(D_x(P,L)\) and \(D_y(P,L)\) be
the lengths of the longest decreasing subsequences of the \(X\)-ranks
and \(Y\)-ranks read in the order \(L\), respectively. Both quantities
are zero on the empty poset. If \(C\) is a subposet and \(L\) is an
order of a larger poset, the notation \(h(C,L)\), \(D_x(C,L)\), and
\(D_y(C,L)\) uses the restriction of \(L\) to \(C\), with the coordinate
orders inherited by \(C\).

Take disjoint posets \(U,A,B,V\) of dimension at most two and with
specified coordinate orders. Write \(U_x=(u_1,\ldots,u_m)\) and
\(V_y=(v_1,\ldots,v_n)\), using subscripts \(x,y\) to denote the
respective coordinate orders. Introduce new vertices \(a,b\), together
with \(p_1,\ldots,p_m\) and \(q_1,\ldots,q_n\). Define
\(H=H(U,A,B,V)\) by the following coordinate orders, with lists
concatenated where they appear.
\begin{align*}
 X&=(q_1,\ldots,q_n,b,\ 
      u_1,p_1,\ldots,u_m,p_m,\ A_x,a,B_x,V_x),\\
 Y&=(U_y,A_y,a,B_y,\ 
      q_1,v_1,\ldots,q_n,v_n,\ b,p_1,\ldots,p_m).
\end{align*}
An empty input block contributes an empty list.

The vertices in \(U,A,\{a\},B,V\) form an ordinal sum, meaning that
every vertex in an earlier block is below every vertex in a later
block. The remaining vertices form the chain
\(q_1<\cdots<q_n<b<p_1<\cdots<p_m\). Thus, if all four input blocks
have width at most \(w-1\) and \(w\ge 2\), then \(H\) has width at most
\(w\). Each input block is consecutive in at least one coordinate
order, so its cover edges remain covers in \(H\). The pairs \(u_i p_i\)
and \(q_i v_i\) are also covers, since their endpoints are consecutive
in \(X\) and \(Y\), respectively, and occur in the same order in the
other coordinate.

\begin{lemma}\label{lem:construction}
For each linear extension \(L\) of \(H\), the following implications hold.
\begin{align*}
 a<_L b \quad&\Longrightarrow\quad
 \begin{cases}
 h(H,L)\ge h(A,L)+D_x(U,L),\\
 D_x(H,L)\ge 1+\max\{D_x(U,L),D_x(A,L)\};
 \end{cases}\\
 b<_L a \quad&\Longrightarrow\quad
 \begin{cases}
 h(H,L)\ge h(B,L)+D_y(V,L),\\
 D_y(H,L)\ge 1+\max\{D_y(B,L),D_y(V,L)\}.
 \end{cases}
\end{align*}
\end{lemma}

\begin{proof}
If \(a<_L b\), then \(U\) precedes \(A\), and every \(p_i\) follows \(A\).
For a decreasing subsequence of \(X\)-ranks in \(U\), the corresponding
vertices \(u_i\) occur in decreasing index order in \(L\), while their
partners \(p_i\) occur in increasing index order because they lie on
a chain. The corresponding cover edges are nested and each contains
every edge of \(A\) between its endpoints in \(L\). Also, \(b\) follows
\(U\) and \(A\) in \(L\) and precedes both in \(X\), so it can be
appended to a decreasing subsequence from either block.

If \(b<_L a\), then every \(q_i\) precedes \(B\), and \(V\) follows \(B\).
A decreasing subsequence of \(Y\)-ranks in \(V\) gives nested edges
\(q_i v_i\) containing all edges of \(B\) between their endpoints.
Here \(b\) precedes \(B\) and \(V\) in \(L\) and follows both in \(Y\),
so it can be prepended to a decreasing subsequence from either block.
\end{proof}

We record the auxiliary property from Felsner, Ueckerdt, and Wille
\cite[Lemma 3 of the arXiv version]{FUW21}. Let \(S_1\) be a singleton
and set \(S_w=H(\varnothing,S_{w-1},S_{w-1},\varnothing)\) for \(w\ge 2\),
with disjoint copies as inputs. The width is at most \(w\). For every
linear extension \(L\),
\begin{equation}\label{eq:S}
 D_x(S_w,L)+D_y(S_w,L)\ge w+1.
\end{equation}
At \(w=1\) both terms are one. In the first case of
Lemma~\ref{lem:construction}, the sum increases by at least one
relative to the left copy, since the \(x\)-term increases and the
\(y\)-term is at least its value on that copy. In the second case,
the \(y\)-term increases relative to the right copy and the
\(x\)-term is at least its value on that copy. This proves
\eqref{eq:S} by induction.

\section{The lower bound}

\begin{proof}[Proof of Theorem~\ref{thm:main}]
Fix \(\alpha\in(0,1/2)\) and put \(\beta=1-\alpha\) and
\(\rho=\alpha/\beta<1\). For \(s,t\ge 0\) define
\[
 b(s)=\frac{\alpha s^2}{2},
 \qquad
 g(s,t)=b(s)+\frac{(\beta s-t)_+^2}{2\beta},
 \qquad z_+=\max\{z,0\}.
\]
In particular, \(g(s,t)\) is nonincreasing in \(t\).
Choose positive integers \(K,N,M\) so that
\[
 K\ge \frac{2\beta\rho}{(1-\rho)^2},\qquad
 N\ge \max\left\{\frac{2\beta\alpha}{(1-2\alpha)^2},
                  1+\frac{K-1}{\beta}+\rho K\right\},
 \qquad
 M\ge 1+\frac{N^2}{2}.
\]

We construct \(P_w\) and \(T_w\), each with specified coordinate orders
and width at most \(w\). Write \(s=(w-M)_+\). The two inductive claims,
each for every linear extension \(L\) of the indicated poset, are
\begin{equation}\label{eq:claims}
 h(P_w,L)\ge b(s),
 \qquad
 h(T_w,L)\ge g\bigl(s,D_x(T_w,L)-1\bigr).
\end{equation}
For \(w\le M+N\), let both \(P_w\) and \(T_w\) be the ordinal sum
of two \(w\)-element antichains. The two coordinate orders can list
the antichains in the same block order and reverse the order within
each antichain. All pairs from the first to the second antichain are
covers, and pairing the first antichain with the second in reverse
order in \(L\) gives a rainbow of size \(w\). When \(w\le M\), we
have \(s=0\) and both bounds are zero. For \(M<w\le M+N\), we have
\(g(s,t)\le g(s,0)=s^2/2\le N^2/2<w\), which proves both base claims.

For \(w>M+N\), define
\begin{align*}
 P_w&=H(T_{w-1},P_{w-1},P_{w-1},T_{w-1}^{\mathrm{swap}}),\\
 T_w&=H(T_{w-1},T_{w-1},T_{w-1},S_{w-1})\oplus P_w .
\end{align*}
All inputs are fresh copies. The superscript \(\mathrm{swap}\)
exchanges the two coordinate orders, and \(\oplus\) denotes the
ordinal sum, realized by concatenating the two blocks in each
coordinate. In particular, the ordinal sum preserves the cover
edges inside each summand. Both constructions have width at most
\(w\), and the value of the shifted width at \(w-1\) is \(s-1\).

\medskip
\noindent\textbf{The bound for \(P_w\).}
Use Lemma~\ref{lem:construction} with the case determined by \(L\).
Let \(k\) be \(D_x\) on the left copy of \(T_{w-1}\) in the first
case, and \(D_y\) on the right copy of \(T_{w-1}^{\mathrm{swap}}\)
in the second. The latter is \(D_x\) for the unswapped coordinate
orders. The matching edges enclose a copy of \(P_{w-1}\), and the
corresponding copy of \(T_{w-1}\) also retains its own cover edges.
Thus the induction gives
\[
 h(P_w,L)\ge\max\{b(s-1)+k,\ g(s-1,k-1)\}.
\]
If \(k\ge\alpha s\), the first term reaches \(b(s)\), since
\(b(s)-b(s-1)\le\alpha s\). If \(k<\alpha s\), then
\(\beta(s-1)-(k-1)>(1-2\alpha)s\), and
\[
 g(s-1,k-1)\ge
 b(s-1)+\frac{(1-2\alpha)^2s^2}{2\beta}
 \ge b(s-1)+\alpha s.
\]
The last inequality follows from \(s>N\). This proves the first claim.

\medskip
\noindent\textbf{The bound for \(T_w\).}
Let \(t=D_x(T_w,L)-1\). If \(t\ge\beta s\), then
\(g(s,t)=b(s)\), and the summand \(P_w\) yields the claimed bound.
Suppose \(t<\beta s\), and consider the two cases for the copy of \(H\)
in \(T_w\).

If \(b<_L a\) for its two distinguished vertices, then
\(D_x(S_{w-1},L)\le t+1\), so \eqref{eq:S} gives
\(D_y(S_{w-1},L)\ge w-t-1\). The matching edges enclose the right
inner copy of \(T_{w-1}\), whose first-coordinate decreasing
subsequence length is at most \(t+1\). Lemma~\ref{lem:construction}
and monotonicity of \(g\) give
\[
 h(T_w,L)\ge g(s-1,t)+w-t-1.
\]
For fixed \(t\), the derivative of \(g(s,t)\) in \(s\) is
\(\alpha s+(\beta s-t)_+\), a nondecreasing function of \(s\).
At the current \(s\) this derivative equals \(s-t\). Hence
\[
 g(s,t)-g(s-1,t)\le s-t\le w-t-1,
\]
where the last inequality uses \(w-s=M\ge 1\).

If \(a<_L b\) for the distinguished vertices, let \(j\) be the
first-coordinate decreasing subsequence length on the first
input block \(U\) of \(H\). By Lemma~\ref{lem:construction},
\(1\le j\le t\), and the first-coordinate decreasing subsequence
length on \(A\) is also at most \(t\). The induction on \(A\) and
\(U\) gives
\[
 h(T_w,L)\ge
 \max\{g(s-1,t-1)+j,\ g(s-1,j-1)\}.
\]
Since \(t<\beta s\), we have \(t-1<\beta(s-1)\). Substituting in \(g\)
gives
\[
 g(s,t)-g(s-1,t-1)=\rho(t-\tfrac12).
\]
The first term of the maximum suffices if \(j\ge\rho(t-\tfrac12)\).
Otherwise, let \(\delta=t-j\). Then \(\delta\ge 1\) and
\(\delta>(1-\rho)t\). The difference supplied by the second term is
\[
 g(s-1,j-1)-g(s-1,t-1)
 =
 \delta\left(s-1-\frac{t-1}{\beta}\right)+\frac{\delta^2}{2\beta}.
\]
The coefficient of \(\delta\) is positive. For \(t\ge K\), the
quadratic term alone exceeds
\((1-\rho)^2t^2/(2\beta)\ge\rho t\).
For \(t<K\), the choice of \(N\) and \(s>N\) give
\(s-1-(t-1)/\beta\ge\rho K\), so the linear term is at least
\(\rho K>\rho t\). In either case, the second term of the maximum
reaches \(g(s,t)\). This completes the induction.

Thus \(\qn(P_w)\ge b((w-M)_+)\), which gives the first assertion
of the theorem. Taking the lower limit as \(w\to\infty\) for each
fixed \(\alpha<1/2\), and then taking \(\alpha\uparrow 1/2\), yields
\(\liminf_{w\to\infty}F(w)/w^2\ge 1/4\).
\end{proof}

\section*{Use of generative AI}
OpenAI's ChatGPT was used to develop the recursive construction and prepare this manuscript.


\begin{thebibliography}{9}

\bibitem{FUW21}
S.~Felsner, T.~Ueckerdt, and K.~Wille.
\newblock On the queue-number of partial orders.
\newblock In \emph{Graph Drawing and Network Visualization (GD 2021)},
Lecture Notes in Computer Science 12868, pp.~231--241. Springer, 2021.
\newblock \href{https://doi.org/10.1007/978-3-030-92931-2_17}
  {DOI: 10.1007/978-3-030-92931-2\_17}.
\newblock \href{https://arxiv.org/abs/2108.09994}{arXiv:2108.09994}.

\bibitem{HP97}
L.~S. Heath and S.~V. Pemmaraju.
\newblock Stack and queue layouts of posets.
\newblock \emph{SIAM Journal on Discrete Mathematics},
10(4):599--625, 1997.
\newblock \href{https://doi.org/10.1137/S0895480193252380}
  {DOI: 10.1137/S0895480193252380}.

\bibitem{Pup23}
S.~Pupyrev.
\newblock Queue layouts of two-dimensional posets.
\newblock In \emph{Graph Drawing and Network Visualization (GD 2022)},
Lecture Notes in Computer Science 13764, pp.~353--360. Springer, 2023.
\newblock \href{https://doi.org/10.1007/978-3-031-22203-0_25}
  {DOI: 10.1007/978-3-031-22203-0\_25}.
\newblock \href{https://arxiv.org/abs/2208.12802}{arXiv:2208.12802}.

\end{thebibliography}
\end{document}